\documentclass[11pt,a4paper]{article}

\usepackage[utf8]{inputenc}
\usepackage{amsmath}
\usepackage{amssymb}
\usepackage{amsthm}
\usepackage{amsfonts}
\usepackage{hyperref}

\usepackage{orcidlink}
\usepackage{authblk}

\newcommand{\N}{\mathbb{N}}

\newcommand{\R}{\mathbb{R}}

\newtheorem{theorem}{Theorem}

\theoremstyle{definition}

\title{On the gap-summability condition for ultrametric images of the Cantor space}
\author{Rafael Reno S. Cantuba\thanks{Department of Mathematics, De La Salle University, 2401 Taft Ave., Manila, 1004 Philippines, email: rafael.cantuba@dlsu.edu.ph. The research for this paper was supported by the Research Grants Management Office (RGMO) of De La Salle University, grant no.: 02FR1TAY24-1TAY25.}\\ ORCID: 0000-0002-4685-8761\orcidlink{0000-0002-4685-8761}}
\date{}

\begin{document}

\maketitle

\begin{abstract}
Earlier work on smooth images of the irrationals considers the problem of parametrizing the Hausdorff dimension of analytic subsets of the unit interval by smooth functions, noting that a gap-summability condition on the complementary intervals of the closure arises naturally from Taylor's theorem. In this short note, we record an elementary observation on the role of the domain metric in that condition. When the Euclidean unit interval is replaced by the Cantor space equipped with its standard ultrametric, we construct, for every integer $n \ge 2$, a compact subset of the unit interval of vanishing $(1/n)$-dimensional Hausdorff measure that is the image of the Cantor space under an order-preserving homeomorphism satisfying a uniform sub-polynomial growth condition of order 
$n$, yet fails the corresponding gap-summability condition. This confirms in a self-contained manner that the finiteness of the gap sum is tied to the Euclidean interval structure of the domain rather than to the pointwise order-$n$ vanishing bound alone.
\end{abstract}

\vspace{0.5em}
\noindent
\begin{quote}

    \vspace{0.5em}
\end{quote}

\section{Introduction}

Descriptive set-theoretic and measure-theoretic properties of smooth images of the irrationals were investigated in \cite{dan07}. This was motivated by earlier characterizations of sets where the level sets of $C^n$ functions on $I = [0,1]$ are large \cite{dan01}. In those characterizations, for a subset $M \subseteq I$, the closure $\overline{M}$ is required to have $(1/n)$-dimensional Hausdorff measure $\mathcal{H}^{1/n}(\overline{M}) = 0$ (see, for instance, \cite{fed69}) together with the ``gap-summability condition''
\[
    \sum_{i=1}^{\infty} |J_i|^{1/n} < \infty,
\]
where $\{J_i\}_{i=1}^{\infty}$ denotes the collection of connected components of $I \setminus \overline{M}$. As remarked in \cite{dan07}, this condition arises from applying Taylor's theorem on the intervals contiguous to the set of points where the first $n$ derivatives vanish. When Peano derivatives (see, for instance, \cite{wei95}) on subsets of $[0,1]$ are considered in Section~3 of \cite{dan07}, the condition $\beta_n$ persists in the classes of analytic sets used to formulate necessary and sufficient conditions for being the image of a function whose first $n$ Peano derivatives vanish everywhere.

The purpose of the present note is merely observational. We ask whether a condition of the form $\sum_{i=1}^{\infty} |J_i|^{1/n} < \infty$ remains necessary if one retains the scaling condition $|f(x)-f(y)| = o(d(x,y)^n)$ but replaces the Euclidean domain $[0,1]$ with the Cantor space $\mathcal{C} = \{0,1\}^{\N}$ equipped with its standard ultrametric $d$. For every integer $n \ge 2$, we show by an explicit symmetric Cantor set construction that the answer is negative: there exists a compact set $K \subseteq [0,1]$ with $\mathcal{H}^{1/n}(K) = 0$ and $\beta_n(K) = \infty$ that is the image of $(\mathcal{C}, d)$ under an order-preserving homeomorphism satisfying $|f(x)-f(y)| = o(d(x,y)^n)$ uniformly on $\mathcal{C}$. (When $n = 1$, the disjointness of the complementary intervals $\{J_i\}$ inside $[0,1]$ always forces $\beta_1(K) = \sum_{i=1}^{\infty} |J_i| \le 1 < \infty$, so $n \ge 2$ is the only non-trivial case.)

\section{Preliminaries}

Let $\N = \{1, 2, 3, \dots\}$ denote the set of all positive integers. We define the Cantor space $\mathcal{C}$ to be the set of infinite binary sequences
\[
    \mathcal{C} = \{0, 1\}^{\N},
\]
equipped with the lexicographic order $\prec$: for distinct $x = (x_k)_{k=1}^{\infty}$ and $y = (y_k)_{k=1}^{\infty}$ in $\mathcal{C}$, we write $x \prec y$ if $x_m < y_m$ where $m = \min\{k \in \N : x_k \neq y_k\}$. We equip $\mathcal{C}$ with the standard ultrametric $d : \mathcal{C} \times \mathcal{C} \to [0, \infty)$ defined by
\[
    d(x, y) = \begin{cases}
        2^{-\min\{k \in \N \,:\, x_k \neq y_k\}} & \text{if } x \neq y, \\
        0 & \text{if } x = y.
    \end{cases}
\]
For any integer $k \ge 0$ and any finite binary word $\sigma \in \{0, 1\}^k$ (with $\{0,1\}^0 = \{\emptyset\}$ containing only the empty word), we write $\sigma 0$ and $\sigma 1$ for the words of length $k+1$ obtained by appending $0$ or $1$ to $\sigma$, respectively. For $x \in \mathcal{C}$ and $k \ge 0$, we denote by $x|_k = (x_1, \dots, x_k) \in \{0,1\}^k$ the prefix of $x$ of length $k$ (with $x|_0 = \emptyset$).

For a subset $E \subseteq \R$ and $s > 0$, the $s$-dimensional Hausdorff outer measure of $E$ is given by
\[
    \mathcal{H}^s(E) = \lim_{\delta \to 0^+} \mathcal{H}^s_\delta(E),
\]
where
\[
    \mathcal{H}^s_\delta(E) = \inf\left\{ \sum_{j=1}^{\infty} (\operatorname{diam} U_j)^s : E \subseteq \bigcup_{j=1}^{\infty} U_j \text{ and } \operatorname{diam} U_j \le \delta \text{ for all } j \in \N \right\}.
\]
Finally, for a compact set $K \subseteq [0,1]$ and an integer $n \ge 1$, if $\{J_i\}_{i=1}^{\infty}$ is the collection of connected components of $[\min K, \max K] \setminus K$, we write
\[
    \beta_n(K) := \sum_{i=1}^{\infty} |J_i|^{1/n},
\]
where $|J_i|$ denotes the length (diameter) of the open interval $J_i$.

\section{Main result}

We now construct, for each integer $n \ge 2$, an explicit symmetric Cantor set $K \subseteq [0,1]$ showing that the uniform vanishing condition $|f(x)-f(y)| = o(d(x,y)^n)$ on $(\mathcal{C}, d)$ still forces $\mathcal{H}^{1/n}(K) = 0$ but does not force the finiteness of the gap sum $\beta_n(K)$.

\begin{theorem}
Let $\mathcal{C} = \{0, 1\}^{\N}$ be the Cantor space equipped with the standard ultrametric
\[
    d(x, y) = \begin{cases}
        2^{-\min\{k \ge 1 \,:\, x_k \neq y_k\}} & \text{if } x \neq y, \\
        0 & \text{if } x = y,
    \end{cases}
\]
where $x = (x_1, x_2, \dots)$ and $y = (y_1, y_2, \dots)$ lie in $\mathcal{C}$. For every integer $n \ge 2$, there exist a compact set $K \subseteq [0, 1]$ and an order-preserving homeomorphism $f : (\mathcal{C}, d) \to K$ such that:
\begin{enumerate}
    \item\label{iThm} $|f(x) - f(y)| = o\big(d(x, y)^n\big)$ uniformly on $\mathcal{C}$, that is,
    \[
        \lim_{r \to 0^+} \sup\left\{ \frac{|f(x) - f(y)|}{d(x, y)^n} : x, y \in \mathcal{C},\; 0 < d(x, y) \le r \right\} = 0;
    \]
    \item\label{iiThm} $\mathcal{H}^{1/n}(K) = 0$; and
    \item\label{iiiThm} $\beta_n(K) = \sum_{i=1}^{\infty} |J_i|^{1/n} = \infty$, where $\{J_i\}_{i=1}^{\infty}$ are the connected components of $[\min K, \max K] \setminus K$.
\end{enumerate}
\end{theorem}

\begin{proof}
Fix an integer $n \ge 2$. Since $n - 1 \ge 1$, we have $2^{-(n-1)} \in (0, 1)$. For every $k \in \N$, we have $k^{-n} \le 1$, so $0 < k^{-n} 2^{-k(n-1)} \le 2^{-k(n-1)}$. By comparison with the convergent geometric series $\sum_{k=1}^{\infty} 2^{-k(n-1)}$, the series
\[
    S_n = \sum_{k=1}^{\infty} k^{-n} 2^{-k(n-1)}
\]
converges to a finite positive real number. Set $c = \frac{2}{S_n} > 0$, and for each integer $k \ge 1$, define the gap length
\[
    g_k = c \, k^{-n} 2^{-kn} > 0.
\]
Then the weighted sum of gap lengths satisfies
\[
    \sum_{k=1}^{\infty} 2^{k-1} g_k
    = \sum_{k=1}^{\infty} \frac{c}{2} \, k^{-n} 2^{-k(n-1)}
    = \frac{c}{2} S_n
    = 1.
\]
For each integer $k \ge 0$, define
\[
    \ell_k = \sum_{j=k+1}^{\infty} 2^{j - 1 - k} g_j.
\]
For every $k \ge 0$, the series defining $\ell_k$ converges because $2^{j-1-k} g_j = 2^{-k} \cdot 2^{j-1} g_j$ and $\sum_{j=1}^{\infty} 2^{j-1} g_j = 1$. Moreover, $\ell_k > 0$ since every term is strictly positive, $\ell_0 = \sum_{j=1}^{\infty} 2^{j-1} g_j = 1$, and for every $k \ge 0$ we have the exact recurrence
\begin{align*}
    2\ell_{k+1} + g_{k+1}
    &= 2 \sum_{j=k+2}^{\infty} 2^{j - 1 - (k+1)} g_j + g_{k+1}, \\
    &= \sum_{j=k+2}^{\infty} 2^{j - 1 - k} g_j + 2^{(k+1) - 1 - k} g_{k+1}, \\
    &= \sum_{j=k+1}^{\infty} 2^{j - 1 - k} g_j = \ell_k.
\end{align*}

We next establish an upper bound on $\ell_k$ for all $k \ge 0$. Fix $k \ge 0$. For every integer $j \ge k + 1$, since $j \ge k + 1 \ge 1$ and $n \ge 2$, we have $j^{-n} \le (k+1)^{-n}$. Hence
\begin{align*}
    \ell_k
    &= \frac{c}{2^{k+1}} \sum_{j=k+1}^{\infty} j^{-n} 2^{-j(n-1)}, \\
    &\le \frac{c}{2^{k+1}} (k+1)^{-n} \sum_{j=k+1}^{\infty} 2^{-j(n-1)}, \\
    &= \frac{c}{2^{k+1}} (k+1)^{-n} \cdot \frac{2^{-(k+1)(n-1)}}{1 - 2^{-(n-1)}}.
\end{align*}
Since $2^{-(k+1)} \cdot 2^{-(k+1)(n-1)} = 2^{-(k+1)n}$, letting $C_n = \frac{c}{1 - 2^{-(n-1)}} > 0$ yields
\begin{flalign}
   && \ell_k &\le C_n (k+1)^{-n} 2^{-(k+1)n},& (k \in \{0,1,2,\ldots\}).\label{eq:lk-bound}
\end{flalign}
In particular, $\lim_{k \to \infty} \ell_k = 0$.

We now define recursively a family of non-empty closed intervals\linebreak $\{I_\sigma : k \ge 0,\; \sigma \in \{0,1\}^k\}$ contained in $[0,1]$ such that $|I_\sigma| = \ell_k$ for every $\sigma \in \{0,1\}^k$. Set $I_\emptyset = [0,1]$, which satisfies $|I_\emptyset| = 1 = \ell_0$. Suppose that for some $k \ge 0$ and some $\sigma \in \{0,1\}^k$, the closed interval $I_\sigma = [a_\sigma, b_\sigma]$ has been defined with $b_\sigma - a_\sigma = \ell_k$. Using the recurrence $\ell_k = 2\ell_{k+1} + g_{k+1}$, we define 
\[
    I_{\sigma 0} := [a_\sigma, \, a_\sigma + \ell_{k+1}],\qquad
    I_{\sigma 1} := [b_\sigma - \ell_{k+1}, \, b_\sigma],
\]
and the open middle gap interval
\[
    G_\sigma = (a_\sigma + \ell_{k+1}, \, b_\sigma - \ell_{k+1}).
\]
Since $b_\sigma - \ell_{k+1} - (a_\sigma + \ell_{k+1}) = \ell_k - 2\ell_{k+1} = g_{k+1} > 0$, we obtain the following: the sets $I_{\sigma 0}$ and $I_{\sigma 1}$ are disjoint closed subintervals of $I_\sigma$ of length $\ell_{k+1}$; the set $G_\sigma$ is a non-empty open subinterval of $I_\sigma$ of length $g_{k+1}$; every point of $I_{\sigma 0}$ is strictly less than every point of $G_\sigma$, which is strictly less than every point of $I_{\sigma 1}$; and  $I_\sigma$ is the disjoint union of $I_{\sigma 0}$, $G_\sigma$, $I_{\sigma 1}$, which we write as $I_\sigma = I_{\sigma 0} \sqcup G_\sigma \sqcup I_{\sigma 1}$.

By induction on $k$, for each $k \ge 0$, the $2^k$ closed intervals in the collection $\{I_\sigma : \sigma \in \{0,1\}^k\}$ are pairwise disjoint subsets of $[0,1]$, each of length $\ell_k$. Define the set
\[
    K = \bigcap_{k=0}^{\infty} \bigcup_{\sigma \in \{0,1\}^k} I_\sigma \subseteq [0, 1].
\]
For each $k \ge 0$, the finite union $K_k = \bigcup_{\sigma \in \{0,1\}^k} I_\sigma$ is compact. Therefore $K$, being an intersection of compact subsets of $[0,1]$, is compact. Notice also that $0$ is the left endpoint of $I_{0^k}$ for every $k \ge 0$ (where $0^k \in \{0,1\}^k$ is the word of $k$ zeros), so $0 \in K$. Similarly, $1$ is the right endpoint of $I_{1^k}$ for every $k \ge 0$, so $1 \in K$. Since $K \subseteq [0,1]$, it follows that $\min K = 0$ and $\max K = 1$.

Now define $f : \mathcal{C} \to K$. Fix any $x \in \mathcal{C}$. The sequence $(I_{x|_k})_{k=0}^{\infty}$ is a nested sequence of non-empty compact intervals with diameters $|I_{x|_k}| = \ell_k \to 0$ as $k \to \infty$. By the Cantor intersection theorem, $\bigcap_{k=0}^{\infty} I_{x|_k}$ contains a unique point, which we denote by $f(x)$. Since $f(x) \in I_{x|_k} \subseteq K_k$ for every $k \ge 0$, we have $f(x) \in K$. Thus $f : \mathcal{C} \to K$ is well defined.

We now verify that $f$ is an order-preserving bijection.

To show that $f$ is strictly increasing, and hence injective, let $x, y \in \mathcal{C}$ satisfy $x \prec y$, and set $m = \min\{k \in \N : x_k \neq y_k\}$. Then $x|_{m-1} = y|_{m-1} =: \sigma$, $x_m = 0$, and $y_m = 1$. Therefore $f(x) \in I_{\sigma 0}$ and $f(y) \in I_{\sigma 1}$. By construction, every point of $I_{\sigma 0}$ is strictly less than every point of $I_{\sigma 1}$, so $f(x) < f(y)$.

For a proof of the surjectivity of $f$, let $t \in K$. For each $k \ge 0$, since $t \in K_k$ and the intervals $\{I_\sigma : \sigma \in \{0,1\}^k\}$ are pairwise disjoint, there is a unique word $\sigma^{(k)} \in \{0,1\}^k$ such that $t \in I_{\sigma^{(k)}}$. For each $k \ge 0$, since $I_{\sigma^{(k+1)}}$ is contained in the unique level-$k$ interval containing it and $t \in I_{\sigma^{(k)}} \cap I_{\sigma^{(k+1)}}$, the word $\sigma^{(k)}$ must be the prefix of $\sigma^{(k+1)}$ of length $k$. Hence there exists a unique $x \in \mathcal{C}$ such that $x|_k = \sigma^{(k)}$ for all $k \ge 0$. Then $t \in \bigcap_{k=0}^{\infty} I_{x|_k} = \{f(x)\}$, so $f(x) = t$.

We now prove assertions \ref{iThm}--\ref{iiiThm} of the theorem statement. \\

\noindent\ref{iThm} Let $x, y \in \mathcal{C}$ be distinct, and set $m = \min\{k \in \N : x_k \neq y_k\}$. Then $d(x, y) = 2^{-m}$, and $x|_{m-1} = y|_{m-1} =: \sigma \in \{0,1\}^{m-1}$. Both $f(x)$ and $f(y)$ belong to the closed interval $I_\sigma$, which has length $\ell_{m-1}$. Applying \eqref{eq:lk-bound} with $k = m - 1 \ge 0$, we obtain
\[
    |f(x) - f(y)| \le \ell_{m-1} \le C_n m^{-n} 2^{-mn} = C_n m^{-n} d(x, y)^n.
\]
Dividing both sides by $d(x, y)^n > 0$ gives
\begin{equation}\label{eq:little-oh}
    \frac{|f(x) - f(y)|}{d(x, y)^n} \le \frac{C_n}{m^n}.
\end{equation}
Now let $\varepsilon > 0$ be arbitrary. Choose an integer $M \in \N$ large enough that $\frac{C_n}{M^n} < \varepsilon$, and set $r_0 = 2^{-M} > 0$. For any $r \in (0, r_0]$ and any $x, y \in \mathcal{C}$ with $0 < d(x, y) \le r$, letting $m = \min\{k \in \N : x_k \neq y_k\}$, we have $2^{-m} = d(x, y) \le r \le 2^{-M}$, which implies $m \ge M$. By \eqref{eq:little-oh}, it follows that
\[
    \frac{|f(x) - f(y)|}{d(x, y)^n} \le \frac{C_n}{m^n} \le \frac{C_n}{M^n} < \varepsilon.
\]
Taking the supremum over all $x, y \in \mathcal{C}$ with $0 < d(x, y) \le r$, we obtain
\[
    \sup\left\{ \frac{|f(x) - f(y)|}{d(x, y)^n} : x, y \in \mathcal{C},\; 0 < d(x, y) \le r \right\} \le \frac{C_n}{M^n} < \varepsilon,
\]
for every $r \in (0, r_0]$. Since $\varepsilon > 0$ was arbitrary, assertion \ref{iThm} holds. In particular, \eqref{eq:little-oh} implies that $f$ is continuous on $(\mathcal{C}, d)$ (since $|f(x)-f(y)| \le C_n d(x,y)^n$ for all $x, y \in \mathcal{C}$). Because $(\mathcal{C}, d)$ is compact and $K \subseteq [0,1]$ is Hausdorff, the continuous bijection $f : (\mathcal{C}, d) \to K$ is a homeomorphism.\\

\noindent\ref{iiThm}. Let $\delta > 0$ and $\varepsilon > 0$ be arbitrary. Because $\lim_{k \to \infty} \ell_k = 0$ and because $\lim_{k \to \infty} \frac{C_n^{1/n}}{2(k+1)} = 0$, we may choose an integer $k \ge 0$ such that both $\ell_k \le \delta$ and $\frac{C_n^{1/n}}{2(k+1)} < \varepsilon$. The finite family $\{I_\sigma : \sigma \in \{0,1\}^k\}$ covers $K$, and every interval in this family satisfies $\operatorname{diam} I_\sigma = \ell_k \le \delta$. Using \eqref{eq:lk-bound}, 
\begin{align*}
    \mathcal{H}^{1/n}_\delta(K)
    &\le \sum_{\sigma \in \{0,1\}^k} (\operatorname{diam} I_\sigma)^{1/n}
    = 2^k \ell_k^{1/n}, \\
    &\le 2^k \left( C_n (k+1)^{-n} 2^{-(k+1)n} \right)^{1/n}, \\
    &= 2^k \cdot C_n^{1/n} (k+1)^{-1} 2^{-(k+1)}
    = \frac{C_n^{1/n}}{2(k+1)} < \varepsilon.
\end{align*}
Since $\varepsilon > 0$ was arbitrary, $\mathcal{H}^{1/n}_\delta(K) = 0$ for every $\delta > 0$. Letting $\delta \to 0^+$ yields $\mathcal{H}^{1/n}(K) = 0$.\\

\noindent\ref{iiiThm}. Since $\min K = 0$ and $\max K = 1$, we have \[[\min K, \max K] \setminus K = [0,1] \setminus K.\] By De Morgan's law and the recursive decomposition $I_\sigma = I_{\sigma 0} \sqcup G_\sigma \sqcup I_{\sigma 1}$, we have
\[[0, 1] \setminus K = \bigcup_{k=0}^{\infty} \big( [0,1] \setminus K_{k+1} \big)
= \bigcup_{k=0}^{\infty} \big( K_k \setminus K_{k+1} \big)
= \bigcup_{k=0}^{\infty} \bigsqcup_{\sigma \in \{0,1\}^k} G_\sigma.\]
The open intervals $\{G_\sigma : k \ge 0,\; \sigma \in \{0,1\}^k\}$ are pairwise disjoint: if $\sigma \in \{0,1\}^k$ and $\tau \in \{0,1\}^{k'}$ are distinct, then either $k = k'$ (so $G_\sigma \subseteq I_\sigma$ and $G_\tau \subseteq I_\tau$ are disjoint because $I_\sigma \cap I_\tau = \emptyset$), or without loss of generality $k < k'$, in which case $G_\tau \subseteq I_\tau$ lies in some level-$(k+1)$ interval $I_\rho$ that is disjoint from $G_\sigma$ (if $\sigma$ is a prefix of $\tau$, then $\rho \in \{\sigma 0, \sigma 1\}$; otherwise $I_\rho$ lies in a level-$k$ interval disjoint from $I_\sigma$). Therefore, the connected components $\{J_i\}_{i=1}^{\infty}$ of $[0,1] \setminus K$ are precisely the open intervals $\{G_\sigma : k \ge 0,\; \sigma \in \{0,1\}^k\}$.

For each integer $k \ge 0$, there are $2^k$ words $\sigma \in \{0,1\}^k$, and each interval $G_\sigma$ has length $g_{k+1} = c (k+1)^{-n} 2^{-(k+1)n}$. Summing over all components (all terms being positive), we obtain
\begin{align*}
    \beta_n(K)
    &= \sum_{i=1}^{\infty} |J_i|^{1/n}
    = \sum_{k=0}^{\infty} \sum_{\sigma \in \{0,1\}^k} g_{k+1}^{1/n}, \\
    &= \sum_{k=0}^{\infty} 2^k \left( c (k+1)^{-n} 2^{-(k+1)n} \right)^{1/n}, \\
    &= \sum_{k=0}^{\infty} 2^k \cdot c^{1/n} (k+1)^{-1} 2^{-(k+1)}
    = \frac{c^{1/n}}{2} \sum_{k=0}^{\infty} \frac{1}{k+1} = \infty,
\end{align*}
by the divergence of the harmonic series. This completes the proof.
\end{proof}

Two natural directions remain for further exploration. First, one could examine whether an analogous characterization of the images of $(\mathcal{C}, d)$ under maps satisfying $|f(x)-f(y)| = o(d(x,y)^n)$ holds without any gap-summability condition, or whether a quantity computed from the lengths of the gaps that is easier to make finite than the full sum replaces $\beta_n$. Second, one could investigate the effect of replacing the polynomial decay $d(x,y)^n$ by a general modulus of continuity $\omega(d(x,y))$ and comparing the resulting Hausdorff gauge measures $\mathcal{H}^{\omega^{-1}}$ with the corresponding generalized gap sums.


\begin{thebibliography}{1}

\bibitem{dan01}
E.~D'Aniello and U.~B. Darji, \emph{$C^n$ functions, Hausdorff measures and analytic sets}, Adv. Math. \textbf{164} (2001), 117--143.

\bibitem{dan07}
E.~D'Aniello and U.~B. Darji, \emph{Smooth images of the irrationals}, Real Anal. Exch. \textbf{32} (2007), no.~1, 19--28.

\bibitem{fed69}
H.~Federer, \emph{Geometric Measure Theory}, Springer-Verlag, New York, 1969.

\bibitem{wei95}
C.~Weil, \emph{The Peano notion of higher order differentiation}, Math. Japon. \textbf{42} (1995), no.~3, 587--600.



\end{thebibliography}
\end{document}